\documentclass[a4paper,reqno,11pt]{amsart}
\usepackage[a4paper,margin=2.5cm]{geometry}
\usepackage[T1]{fontenc}
\usepackage[utf8]{inputenc}
\usepackage[english]{babel}
\usepackage{amssymb,amsmath,amsthm,mathtools}
\usepackage[dvipsnames,svgnames,table]{xcolor}
\usepackage{graphicx}
\usepackage{tikz}
\usepackage{caption,subcaption}
\usepackage{lmodern}
\usepackage[foot]{amsaddr}
\usepackage[shortlabels,inline]{enumitem}
\usepackage[unicode=true]{hyperref}
\usepackage[capitalise, noabbrev]{cleveref}
\usepackage{thmtools, thm-restate}
\usepackage{comment}
\usepackage{mdframed}
\usepackage{algorithmicx}
\usepackage[noend]{algpseudocode}

\usepackage{textpos}

\newcommand{\q}[1]{``#1''}
\newcommand{\defin}[1]{\emph{\textcolor{ForestGreen}{#1}}}
\newcommand{\defmath}[1]{\defin{\text{$#1$}}}

\newcommand{\calC}{\mathcal{C}}

\newcommand{\calF}{\mathcal{F}}

\newcommand{\calL}{\mathcal{L}}
\newcommand{\calM}{\mathcal{M}} 
\newcommand{\calN}{\mathcal{N}}

\newcommand{\calP}{\mathcal{P}}

\DeclareMathOperator{\torso}{torso}

\let\leq\leqslant
\let\geq\geqslant

\let\subset\subseteq
\let\subsetneq\varsubsetneq

\let\epsilon\varepsilon

\let\setminus\backslash

\crefformat{equation}{#2(#1)#3}
\crefformat{subsection}{Subsection #2#1#3}

\makeatletter
\def\thm@space@setup{
  \thm@preskip=4mm
  \thm@postskip=0mm
}
\makeatother

\algdef{SE}[DOWHILE]{Do}{doWhile}{\algorithmicdo}[1]{\algorithmicwhile\ #1}

\mdfdefinestyle{dontsplit}{
  hidealllines=true,
  nobreak=true,
  leftmargin=0pt,
  rightmargin=0pt,
  innerleftmargin=0pt,
  innerrightmargin=0pt,
}

\newmdtheoremenv[style=dontsplit]{theorem}{Theorem}
\newmdtheoremenv[style=dontsplit]{lemma}[theorem]{Lemma}
\newmdtheoremenv[style=dontsplit]{observation}[theorem]{Observation}
\newmdtheoremenv[style=dontsplit]{proposition}[theorem]{Proposition}
\newmdtheoremenv[style=dontsplit]{question}[theorem]{Question} 
\newmdtheoremenv[style=dontsplit]{corollary}[theorem]{Corollary} 
\newmdtheoremenv[style=dontsplit]{problem}[theorem]{Problem}
\newmdtheoremenv[style=dontsplit]{conjecture}[theorem]{Conjecture}

\newtheorem*{problem*}{Problem}
\newtheorem*{conjecture*}{Conjecture}
\newtheorem*{remark*}{Remark}
\newtheorem*{question*}{Question} 

\theoremstyle{remark}
\newmdtheoremenv[style=dontsplit]{claim}{Claim}

\crefname{claim}{Claim}{Claims}

\newtheorem*{claim*}{Claim}

\newenvironment{proofclaim}[1][]
	{\vspace{-\topsep}\begin{proof}[Proof of the claim] }{\end{proof}}

\graphicspath{{figs/}}

\setlist[enumerate,1]{label=\textup{(\roman*)}}

\makeatletter
\newcommand{\myitem}[1]{%
\item[#1]\protected@edef\@currentlabel{#1}%
}
\makeatother

\makeatletter
\expandafter\patchcmd\csname\string\proof\endcsname
  {\topsep6\p@\@plus6\p@\relax}
  {\topsep0pt\relax}
  {}
  {\PackageError{mytemplate}{Could not adjust proof spacing}{}}
\makeatother

\hypersetup{
  colorlinks,
  linkcolor={RoyalBlue},
  citecolor={RubineRed},
  urlcolor={blue!80!black},
  pdftitle={Minor-minimal annotated obstructions for K4-minor-free torsos}
}

\newcommand{\Outer}{\mathcal{O}}     
\DeclareMathOperator{\Forb}{Forb}
\DeclareMathOperator{\Ex}{Forb}
\newcommand{\ObsFour}{\Ex(A_K, A_W)}
\newcommand{\ObsOuter}{\Ex(A_K, A_W, A_B)}
\newcommand{\torsobullet}{\bullet}

\newcommand{\stpath}[2]{$#1$--$#2$ path}
\newcommand{\stpaths}[2]{$#1$--$#2$ paths}
\newcommand{\stsubpath}[2]{$#1$--$#2$ subpath}
\newcommand{\stsubpaths}[2]{$#1$--$#2$ subpaths}
\newcommand{\stlinkage}[2]{$#1$--$#2$ linkage}

\begin{document}
\title[Minor-minimal annotated obstructions for $K_4$-minor-free torsos]
{Minor-minimal annotated obstructions for $K_4$-minor-free torsos}

\author[Bartman]{Sara Bartman}
\address[S.~Bartman]{Theoretical Computer Science Department,
  Faculty of Mathematics and Computer Science, Jagiellonian University,
Krak\'ow, Poland}
\email{\href{mailto:sara.bartman.05@gmail.com}{sara.bartman.05@gmail.com}}

\author[Bourneuf]{Romain Bourneuf}
\address[R.~Bourneuf]{Univ. Bordeaux, CNRS, Bordeaux INP, LaBRI, UMR
5800, F-33400 Talence, France}
\email{\href{mailto:romain.bourneuf@ens-lyon.fr}{romain.bourneuf@ens-lyon.fr}}

\author[Hodor]{J\k{e}drzej Hodor}
\address[J.~Hodor]{Theoretical Computer Science Department,
  Faculty of Mathematics and Computer Science and  Doctoral School of
Exact and Natural Sciences, Jagiellonian University, Krak\'ow, Poland}
\email{\href{mailto:jedrzej.hodor@gmail.com}{jedrzej.hodor@gmail.com}}

\author[Rambaud]{Clément Rambaud}
\address[C.~Rambaud]{Technical University of Darmstadt, Germany}
\email{\href{mailto:clement.rambaud@normalesup.org}{clement.rambaud@normalesup.org}}

\thanks{The research of S.~Bartman was supported by the National Science Centre, Poland, under grant no.\ 2023/05/Y/ST6/00079 within the WEAVE-UNISONO program.
The research of R.~Bourneuf was supported by the French National Research Agency under research grants ANR GODASse ANR-24-CE48-4377.
The research of J.\ Hodor was supported by a Polish Ministry of Education and Science grant (Perły Nauki; PN/01/0265/2022).
C.\ Rambaud has been funded by the European Union through European Research Council project WYDRA, grant agreement no. 101230549. Views and opinions expressed are however those of the authors only and do not necessarily reflect those of the European Union or the European Research Council Executive Agency. Neither the European Union nor the granting authority can be held responsible for them.}

\begin{textblock}{20}(12.5, 11.5)
\includegraphics[width=35px]{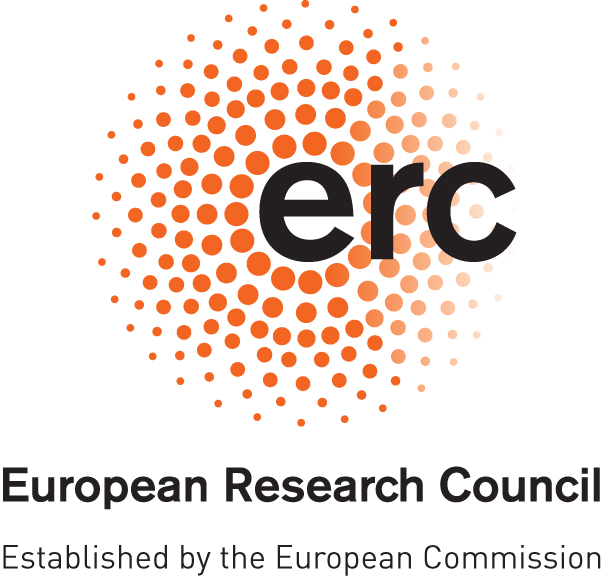}%
\end{textblock}
\begin{textblock}{20}(12.5, 12.2)
\includegraphics[width=35px]{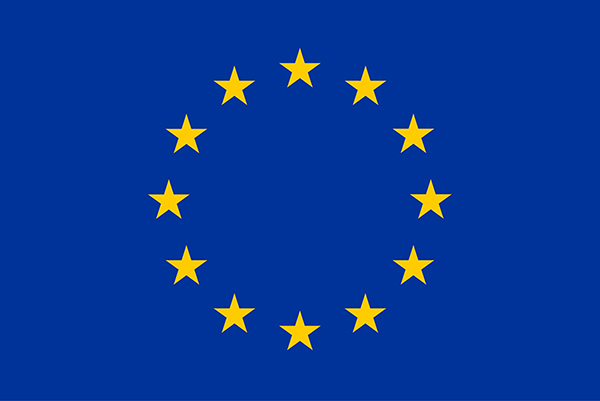}%
\end{textblock}

\begin{abstract}




An annotated graph is a pair $(G,S)$, where $G$ is a graph and $S$ is a set of vertices of $G$. 
We study classes of annotated graphs $(G,S)$ such that the structure of $G$ \emph{around} $S$ is restricted.
For a minor-closed class of graphs $\mathcal{C}$, let $\mathcal{C}^\torsobullet$ be the class of all annotated graphs $(G,S)$ for which there exists $S' \subseteq V(G)$ such that $S\subseteq S'$ and $\torso_G(S')\in\mathcal{C}$.
We determine the minor-minimal annotated obstructions for $\mathcal{C}^\torsobullet$ when $\mathcal{C}$ is the class of $K_4$-minor-free graphs and when $\mathcal{C}$ is the class of outerplanar graphs.
\end{abstract}

\maketitle
\section{Introduction}\label{sec:introduction}

An \defin{annotated graph} is a pair \defin{$(G,S)$}, where $G$ is a graph and $S\subseteq V(G)$ marks a set of important vertices.
Studying graphs from a simple class is useful for both structural and algorithmic purposes.
When we are interested only in $S$, what matters is the simplicity of the structure around $S$, rather than that of $G$ as a whole.
To capture this structure, we may keep other vertices when useful and compress parts of $G$ that need not be seen in detail.
This idea led to the definition of \emph{torso parameters} of graphs.
Torso parameters find applications in both algorithmic~\cite{JS24,Korhonen23,MOR13} and
structural~\cite{quickly-excluding-apex-forest} problems.
See a study of a more general variant by Protopapas, Thilikos, and Wiederrecht~\cite{ColorfulMinors} and a recent study by Dumas, Hodor, Mazur, Micek, Rambaud, and Stamoulis~\cite{dumas2026invitationtorsoparametersannotated}.

Here we ask the corresponding qualitative question: given a graph class $\mathcal C$, when can the structure of $G$ around $S$ be captured by a graph in $\mathcal C$?
Formally, given a graph $G$ and a set $S'\subseteq V(G)$, we define \defin{$\torso_G(S')$} to be the graph with vertex set $S'$ in which distinct vertices $u,v\in S'$ are adjacent if and only if there exists a \stpath{u}{v} in $G$ whose internal vertices lie outside $S'$.
In particular, $G[S']\subseteq\torso_G(S')$.
For every class of graphs $\calC$, let
\[
    \defmath{\calC^\torsobullet}
    = \big\{(G,S) : \text{there exists $S\subseteq S'\subseteq V(G)$
        such that $\torso_G(S')\in\calC$}\big\}.
\]
Thus, $(G,S)\in\calC^\torsobullet$ means that around $S$, the graph  $G$ has the structure of a graph in $\mathcal{C}$.
To see why we allow $S'$ to be larger than $S$, let $G$ be a star and $S$ its set of leaves. Then $\torso_G(S)$ is a clique, whereas $\torso_G(V(G))=G$ is a tree.

More precisely, we are interested in classes of annotated graphs corresponding to classes of graphs closed under taking minors.
There is a very natural way of mimicking the minor relation in the realm 
of annotated graphs.
We say that a family $(B_x : x \in V(H))$ of pairwise disjoint subsets of vertices of $G$ is a \defin{model} of an annotated graph $(H,T)$ in an annotated graph $(G,S)$ if
\begin{enumerate}
    \item for each $x \in V(H)$, $G[B_x]$ is a connected subgraph of $G$;
    \item for all $xy \in E(H)$, there exists $u \in B_x$ and $v \in B_y$ with $uv \in E(G)$; and
    \item for each $x \in T$, there exists $u \in S$ with $u \in B_x$.
\end{enumerate}
We call the sets $B_x$ for $x \in V(H)$ the \defin{branch sets} of the model.
When there exists a model of an annotated graph $(H,T)$ in an annotated graph $(G,S)$, we say that $(H,T)$ is a \defin{minor} of $(G,S)$.
Note that $H$ is a minor of $G$ if and only if $(H,V(H))$ is a minor of $(G,V(G))$.
Moreover, $(G,V(G))\in\calC^\torsobullet$ if and only if $G\in\calC$.
The key property is that if a class of graphs $\calC$ is closed under taking minors, then the class $\calC^\torsobullet$ of annotated graphs is also closed under taking minors.

One of the fundamental results of structural graph theory due to Robertson and Seymour is that all graphs are well-quasi ordered under the minor relation~\cite{GMXX}.
In other words, every class of graphs closed under taking minors has a finite list of minor-minimal obstructions.
In fact, the result of Robertson and Seymour~\cite{GMXXIII} is general enough that it can also be applied to annotated graphs; see also~\cite[Section 2.4]{ColorfulMinors}.
Dumas et al.~\cite{dumas2026invitationtorsoparametersannotated} raised the following meta-question: Given a class of graphs $\calC$ for which we know the minor-minimal obstructions, what are the minor-minimal obstructions of $\calC^\torsobullet$?
They solved a first nontrivial case: if $\calF$ is the class of all forests (i.e.\ $K_3$-minor-free graphs), then $(G,S) \in \calF^\torsobullet$ if and only if $(K_3,V(K_3))$ is not a minor of $(G,S)$~\cite[Theorem~4]{dumas2026invitationtorsoparametersannotated}.
We answer the question for the class of $K_4$-minor-free graphs and for the class of outerplanar graphs.

\begin{figure}[tp]
  \centering
  \includegraphics{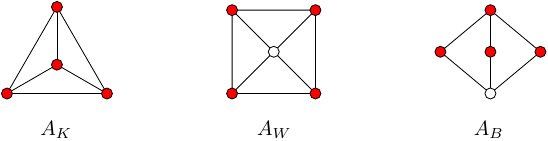}
  \caption{The annotated graphs $A_K$, $A_W$, and
  $A_B$.
  The vertices of the annotated sets are red.
  The annotated graph $A_K$ is isomorphic to $(K_4,V(K_4))$.
  Let $C_4$ be a cycle on $4$ vertices and $W_4$ be obtained from $C_4$ by adding a universal vertex.
  Then, $A_W$ is isomorphic to $(W_4,V(C_4))$.
  Let $T$ consist of all three degree-two vertices and one degree-three vertex of $K_{2,3}$.
  Then, $A_B$ is isomorphic to $(K_{2,3},T)$.
  }
  \label{fig:obstructions}
\end{figure}

Given graphs $H_1,\dots,H_k$ and annotated graphs $A_1,\dots,A_\ell$, we define
\begin{align*}
    \defmath{\Forb(H_1,\dots,H_k)} &= \{G \text{ graph} : \text{for every $i \in [k]$, $H_i$ is not a minor of $G$} \} \text{ and }\\
    \defmath{\Forb(A_1,\dots,A_\ell)} &= \{(G,S) \text{ annotated graph} : \text{for every $i \in [\ell]$, $A_i$ is not a minor of $(G,S)$} \}.
\end{align*}
Let $\defmath{A_T} = (K_3,V(K_3))$ be the triangle annotated everywhere.
Then, the result of Dumas et al.\ can be stated as $\Forb(K_3)^\torsobullet = \Forb(A_T)$.
We state our theorems in this form.
We denote by \defin{$\Outer$} the class of all outerplanar graphs.
It is well-known that $\Outer = \Forb(K_4,K_{2,3})$; see \cite[Theorem~1]{ChartrandHarary1967} or \cite[Theorem (4.2.9)]{Truemper1998}.
Let \defin{$A_K$}, \defin{$A_W$}, and \defin{$A_B$} be as in~\Cref{fig:obstructions}.

\begin{theorem}\label{thm:main}
     $\Forb(K_4)^\torsobullet = \ObsFour$.
\end{theorem}
\begin{theorem}\label{thm:outerplanar}
     $\Outer^\torsobullet = \Forb(A_K,A_W,A_B)$.
\end{theorem}

Fabila-Monroy and Wood~\cite{Fabila-Monroy_Wood_2013} gave a structural characterization of the annotated graphs $(G,S)\in\Forb(A_K)$ with $|S|=4$.
Moore~\cite[Theorem~74]{moore-masters} used their result to prove that every annotated graph $(G,S)$ where $G$ is $3$-connected and $|S| = 4$ contains $A_K$ or $A_W$ as a minor.\footnote{For a positive integer $k$, a graph is \defin{$k$-connected} if it has more than $k$ vertices and remains connected after deleting any set of fewer than $k$ vertices.}
This can lead to an alternative proof of \cref{thm:main}.
For the clarity of the presentation, we elect to avoid this application and keep the proof (almost) self-contained.
The only external ingredient is the $\Forb(K_3)^\torsobullet = \Forb(A_T)$ equality of Dumas et al.~\cite[Theorem~4]{dumas2026invitationtorsoparametersannotated}.

\Cref{thm:main} implies Moore's result directly avoiding the application of Fabila-Monroy and Wood's structural theorem.


\begin{theorem}[{Moore~\cite[Theorem~74]{moore-masters}}]
    Every annotated graph $(G,S)$ with $|S| \geq 4$ where $G$ is $3$-connected contains $A_K$ or $A_W$ as a minor.
\end{theorem}
\begin{proof}
    Let $(G,S)$ be an annotated graph with $|S| \geq 4$ where $G$ is $3$-connected.
    It follows that $\torso_G(S')$ is $3$-connected for every set $S'$ with $S \subset S' \subset V(G)$; see \cref{obs:torso-k-conn}.
    A standard graph-theoretic fact says that each $3$-connected graph contains $K_4$ as a minor.
    Thus, $K_4$ is a minor of $\torso_G(S')$ for every set $S'$ with $S \subset S' \subset V(G)$.
    In particular, $(G,S) \notin \Forb(K_4)^\torsobullet$.
    By \Cref{thm:main}, $(G,S) \notin \ObsFour$, which completes the proof.
\end{proof}

In \cref{sec:prelimiaries}, we introduce necessary notation and basic facts.
In \cref{sec:proof-main,sec:outerplanar}, we prove \cref{thm:main,thm:outerplanar}, respectively,
and in \cref{sec:open}, we discuss further research directions.

\section{Preliminaries}\label{sec:prelimiaries}

For each positive integer $k$, we write $\defin{\text{$[k]$}}=\{1,\ldots,k\}$, and $\defin{\text{$[0]$}} = \emptyset$.
All graphs considered in this paper are finite, simple, and undirected. 
The \defin{null graph} is the graph with no vertices. 
Connected graphs are nonnull.
Given a graph $G$, we denote its vertex set by \defin{$V(G)$} and its edge set by \defin{$E(G)$}.
For an edge $\{u,v\}$, we use the notation \defin{$uv$} or \defin{$vu$}.
Also, an edge is sometimes identified with a path of length one in a graph.
Two subgraphs of a graph are \defin{disjoint} if they have disjoint vertex sets.
For positive integers $n$ and $m$, we denote by \defin{$K_n$} the complete graph on the vertex set $[n]$ and by \defin{$K_{n,m}$} the complete bipartite graph with parts $[n]$ and $[n+m] \setminus [n]$.
A graph isomorphic to $K_3$ is often called a \defin{triangle}.
Two annotated graphs $(G,S)$ and $(H,T)$ are \defin{isomorphic} if 
there is a graph isomorphism $f$ from $G$ to $H$ such that $f(S) = T$.

The \defin{neighbourhood} of a set of vertices $X$ in a graph $G$ is the set of vertices in $G - X$ that are adjacent to some vertex in $X$.
Sometimes, with a slight abuse of notation, we refer to the neighbourhood of a subgraph of a graph, by which we mean the neighbourhood of its vertex set.

Let $G$ be a graph.
For $S,T \subset V(G)$, an \defin{\stpath{S}{T}} is a path in $G$ that is either
a one-vertex path with a vertex in $S\cap T$, or
a path with one endpoint in $S \setminus T$ and the other endpoint in $T\setminus S$ such that no internal vertex is in $S \cup T$.
When $S$ or $T$ is a singleton, say $S=\{u\}$, we simplify the notation to \defin{\stpath{u}{T}} and analogous variants.
For $S,T \subset V(G)$, an \defin{\stlinkage{S}{T}} is a family of pairwise disjoint \stpaths{S}{T}.
The number of paths is the \defin{size} of the linkage.
For a linkage $\calL$, we denote by \defin{$V(\calL)$} and \defin{$E(\calL)$} the vertices and edges of all the paths of $\calL$, respectively.

Let $C,D \subset V(G)$. 
We say that $(C,D)$ is a \defin{separation} of $G$ if $C\cup D= V(G)$ and there is no edge between $C \setminus D$ and $D \setminus C$ in $G$; the \defin{order} of $(C,D)$ is defined as $|C\cap D|$.
We say that $X \subset V(G)$ \defin{separates} $C$ and $D$ in $G$ if no component of $G - X$ intersects both $C$ and $D$.
Recall that Menger's theorem states that for every positive integer $k$, there exists either a \stlinkage{C}{D} of size $k$ or a set $X \subset V(G)$ of size less than $k$ that separates $C$ and $D$ in $G$.

Sometimes, it is handy to use an equivalent characterization of the minor relation of annotated graphs.
An annotated graph $(H,T)$ is a minor of an annotated graph $(G,S)$ if it can be obtained from $(G,S)$ via the following operations: removing vertices or edges, removing vertices from the special set, and contracting an edge, with the contracted vertex in the
special set if and only if at least one endpoint of the edge was in the special set.

A \defin{subdivision} of a graph $H$ in $G$ is a pair $((b_x : x \in V(H)),(P_{e} : e \in E(H)))$ where $b_x \in V(G)$ for each $x \in V(H)$, $P_e$ is a path in $G$ for each $e \in E(H)$, and they satisfy the following conditions: 
\begin{enumerate*}[label={\normalfont(\arabic*)}] 
    \item $b_x \neq b_y$ for all distinct $x,y \in V(H)$; 
    \item the path $P_e$ is a \stpath{b_x}{b_y} when $e = xy$ and it is disjoint from $\{b_z : z \in V(H) \setminus \{x,y\}\}$; and
    \item $P_e$ and $P_{e'}$ are internally disjoint for all distinct $e,e' \in E(H)$.
\end{enumerate*}
Given a subdivision $\calM$ of a graph $H$ in $G$, we write $\defmath{B(\calM)} = \{b_x : x \in V(H)\}$.
Also, we write \defin{$V(\calM)$} for the set of all the vertices in $B(\calM)$ and along the paths in $\calM$; and \defin{$E(\calM)$} for the set of all the edges of the paths of $\calM$.
Recall that if $G$ contains a model of a graph $H$ and the maximum degree of $H$ is at most $3$, then $G$ contains a subdivision of $H$.
For $S \subset V(G)$, we say that a subdivision $\calM$ is \defin{$S$-linked} in $G$ if there is an \stlinkage{S}{B(\calM)} of size $|B(\calM)|$.


We will use implicitly the following simple fact.
If an annotated graph $(H,T)$ is a minor of an annotated graph $(G,S)$ and $(G,S) \in \Forb(A_1,\dots,A_\ell)$ for some annotated graphs $A_1,\dots,A_\ell$, then $(H,T) \in \Forb(A_1,\dots,A_\ell)$.
We will also use the characterization of $\Forb(K_3)^\torsobullet$ mentioned above. 

\begin{lemma}[{\cite[Theorem 4]{dumas2026invitationtorsoparametersannotated}}]\label{lem:forest}
    $\Forb(K_3)^\torsobullet = \Forb(A_T)$, where $A_T = (K_3,V(K_3))$.
\end{lemma}

Next, we state several simple properties of torsos.
The first three 
observations are straightforward.
\begin{observation}\label{lem:compose}
  Let $G$ be a graph and $S_2 \subseteq S_1 \subseteq V(G)$. Then
  $\torso_{\torso_G(S_1)}(S_2) = \torso_G(S_2)$.
\end{observation}

\begin{observation}\label{obs:torso-k-conn}    
    Let $k$ be a positive integer, let $G$ be a graph, and let $S' \subset V(G)$ with $|S'|>k$.
    If $G$ is $k$-connected, 
    then $\torso_G(S')$ is $k$-connected.
\end{observation}

\begin{observation}\label{obs:torso-minor}
    Let $(G,S)$ be an annotated graph and let $D$ be a set with $S \subset D \subset V(G)$.
    \begin{enumerate}
        \item If every component of $G - D$ has at most two neighbours in $D$, then $(\torso_G(D),S)$ is a minor of $(G,S)$.\label{item-2}
        \item If there exists $C \subset V(G)$ such that $(C,D)$ is a separation of order $3$ of $G$ and ${(G[C],C \cap D)}$ contains a model of $(K_3,V(K_3))$, then $(\torso_G(D),S)$ is a minor of $(G,S)$.\label{item-3}
    \end{enumerate}
\end{observation}


\begin{observation}\label{obs:edges-must-be-used}
    Let $(G,S)$ be an annotated graph and let $(C,D)$ be a separation of order at most $3$ of $G$ with $S\subseteq D$ and $G[C]$ connected.
    Let $G'=\torso_G(D)$ and let $u,v\in C\cap D$ be distinct vertices.
    Let $G'-uv$ be obtained from $G'$ by deleting the edge $uv$ if it exists.
    Then $(G'-uv,S)$ is a minor of $(G,S)$.
\end{observation}

\begin{proof}
    Let $w$ be the vertex of $(C\cap D)\setminus\{u,v\}$, if it exists. 
    Contract into $w$ every component of $G[C \setminus D]$ that contains a neighbour of $w$, and delete all the other components.
    Each deleted component can contribute only the edge $uv$ to $\torso_G(D)$. 
    Every other torso edge contributed by a contracted component is incident with $w$ and survives the contraction.
    Thus, after deleting $uv$ if present, we obtain $G'-uv$.
\end{proof}

\begin{observation}\label{obs:no-triangle-minor-one}
    Let $(G,S)$ be an annotated graph and let $(C,D)$ be a separation of order at most $3$ of $G$ with $S \subset D$ and $G[C]$ connected.
    Let $\calM$ be a model of an annotated graph $(H,T)$ in $(\torso_G(D),S)$.
    Suppose that $C$ does not intersect three distinct branch sets of $\calM$ that correspond to a triangle in $H$.
    Then, $(H,T)$ is a minor of $(G,S)$.
\end{observation}
\begin{proof}
    Let $\calM = (B_x : x \in V(H))$.
    Let $X = C \cap D$ and let $R = \{x \in V(H) : B_x \cap X \neq \emptyset\}$.
    If $R = \emptyset$, then $\calM$ is a model of $(H,T)$ in $(G,S)$; thus, assume $R \neq \emptyset$.
    In the case where $|R| \leq 2$, let $x\in R$ be such that the intersection of $B_x$ and $X$ has maximum size.
    We obtain a model of $(H,T)$ in $(G,S)$ from $\calM$ by expanding $B_x$ with the vertex sets of all the components of $G[C \setminus (\bigcup_{x \in R} B_x)]$ that are adjacent to it.
    Therefore, we may assume that $|R| = 3$.
    By the assumption, $H[R]$ is not a triangle. Choose $x,y\in R$ that are not adjacent in $H$, and let $u,v\in C\cap D$ be the corresponding vertices of their branch sets in $\calM$. The vertices $u$ and $v$ lie in different branch sets, so $\calM$ does not use $uv$ within a branch set, and it does not use $uv$ to represent an edge of $H$, since $xy\notin E(H)$. Thus $\calM$ remains a model of $(H, T)$ in $(\torso_G(D)-uv, S)$, and the statement follows from \cref{obs:edges-must-be-used}.
\end{proof}

Iterating \Cref{obs:no-triangle-minor-one} gives the following statement.

\begin{observation}\label{obs:no-triangle-minor-one-many}
    Let $(G,S)$ be an annotated graph and let $D$ be a set with $S \subset D \subset V(G)$.
    Suppose that every component of $G - D$ has at most three neighbours in $D$.
    Let $\calM$ be a model of an annotated graph $(H,T)$ in $(\torso_G(D),S)$.
    Suppose that no component of $G - D$ is adjacent to three distinct branch sets of $\calM$ that correspond to a triangle in $H$.
    Then, $(H,T)$ is a minor of $(G,S)$.

    In particular, if $H$ is a triangle-free graph, then every annotated graph $(H,T)$ that is a minor of $(\torso_G(D),S)$ is a minor of $(G,S)$.
\end{observation}

\section{Proof of Theorem \ref{thm:main}}\label{sec:proof-main}

We begin this section with a brief outline of the proof.
It is easy to check that ${A_K,A_W \notin \Forb(K_4)^\torsobullet}$.
Therefore, $\Forb(K_4)^\torsobullet \subset \ObsFour$.
It suffices to prove the other inclusion, i.e.\ $\ObsFour \subset \Forb(K_4)^\torsobullet$.
We proceed by contradiction by fixing a minimal counterexample ${(G,S) \in \ObsFour \setminus \Forb(K_4)^\torsobullet}$.
Since $(G,S) \notin \Forb(K_4)^\torsobullet$, $G$ contains a model of $K_4$, and in fact a subdivision of $K_4$.
The first case is that there is such a subdivision $\calM$ that is not $S$-linked.
In other words, vertices in $B(\calM)$ are separated from $S$ by a small set.
In this case, we find a proper subset of $V(G)$ containing $S$ whose torso gives an annotated graph with fewer vertices in $\ObsFour \setminus \Forb(K_4)^\torsobullet$ contradicting the minimality of $(G,S)$.
Most of this step is done in \cref{lem:cut}.
The second case is that every subdivision of $K_4$ in $(G,S)$ is $S$-linked.
In this case, we exploit the minimality of the counterexample to show that $(G,S)$ is a very restricted simple annotated graph that contains a model of $A_K$ or $A_W$, which is a contradiction.
To exploit the minimality, it is crucial to prove that an $S$-linked subdivision of $K_4$ in $G$ suffices to ensure that $(G,S) \notin \Forb(K_4)^\torsobullet$; this is the statement of \cref{lem:certify}.

\begin{lemma} 
\label{lem:cut}
  Let $(G,S) \in \ObsFour$.
  If $G$ contains a subdivision of $K_4$ that is not $S$-linked, then there exists a set $D'$ with $S \subseteq D' \subsetneq V(G)$ such that $(\torso_G(D'), S) \in \ObsFour$.
\end{lemma}

\begin{proof}
    Assume that $G$ contains a subdivision $\calM = ((b_1, b_2, b_3, b_4),(P_{ij} : i,j \in [4], i \neq j))$ of $K_4$ that is not $S$-linked.
    Without loss of generality, we may assume that $G$ is connected.
  Since $\calM$ is not $S$-linked, by Menger's theorem there exists a set $X \subset V(G)$ of size at most $3$ that separates $S$ and $B(\calM)$.
  Let $(C,D)$ be a separation of $G$ with $C \cap D = X$ such that $B(\calM) \subset C$ and $C$ is inclusion-wise minimal.
  Note that $S \subset D$.
  Since $|X| \leq 3 < |B(\calM)|$, some vertex of $B(\calM)$ lies in $C \setminus D$, and so $D \neq V(G)$.

    \begin{figure}[tp]
    \centering
    \includegraphics{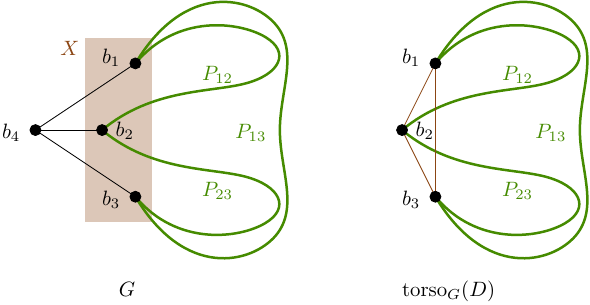}
    \caption{
    An illustration of some objects in the proof of \cref{lem:cut} in the case where $X' = C$.
    }
    \label{fig:threecut}
  \end{figure}

  If the annotated graph $(G[C], X)$ has a model of $(K_3, V(K_3))$, then
  $(\torso_G(D), S)$ is a minor of $(G, S)$ by \cref{obs:torso-minor}.\ref{item-3}.
  In particular, $(\torso_G(D), S) \in \ObsFour$, and the lemma holds with $D' = D$.

    Therefore, we may assume that $(K_3, V(K_3))$ is not a minor of $(G[C], X)$.
    In this case, \cref{lem:forest} implies that there exists a set $X'$ with $X \subseteq X' \subseteq C$ such that
  $\torso_{G[C]}(X')$ is a forest.
  We fix a minimal such $X'$.
  Each component of $G[C]-X'$ has at most two neighbours in $X'$, as
  otherwise there is a triangle in $\torso_{G[C]}(X')$.
  If $X'\neq C$, then the statement of the lemma holds with $D' = D \cup X'$.
  Indeed, $D' \subsetneq V(G)$, and every component of $G - D'$ has at most two neighbours in $G[D']$, so $(\torso_G(D'),S)$ is a minor of $(G,S)$ by \cref{obs:torso-minor}.\ref{item-2}.
  Thus, $(\torso_G(D'),S) \in \ObsFour$, as desired.

    From now on, we assume that $X' = C$.
    In particular, $G[C]$ is a forest.
    If there exists a vertex $v \in C \setminus X$ of degree at most $2$ in $G$, then, $\torso_{G[C]}(C \setminus \{v\})$ is a minor of $G[C]$ (by \cref{obs:torso-minor}.\ref{item-2}); thus, it is also a forest, which contradicts the minimality of $X'$.
    Hence, every vertex in $C \setminus X$ is of degree at least $3$ in $G$.
    In particular, the set of leaves of $G[C]$ is contained in $X$.
    Recall that $B(\calM) \subset C$ and $|B(\calM)| = 4$.
    It follows that $C \setminus X \neq \emptyset$ and there is a vertex in $C$ of degree at least $3$ in $G[C]$.
    Hence, $G[C]$ has at least three leaves and $|X| \geq 3$.
    However, we know that $|X| \leq 3$; thus, $|C\setminus X| = 1$.
    This implies $C = B(\calM)$.

  Without loss of generality, we assume that $X = \{b_1, b_2, b_3\}$ and $C \setminus D = \{b_4\}$; see \cref{fig:threecut}.
  Since $G[C]$ is a forest and $b_4$ has degree at least $3$ in $G[C]$, $G[C]$ is the star with centre $b_4$ and leaf set $X$.
  Recall that $\torso_{G}(D)$ is obtained from $G$ by removing $b_4$ and adding missing edges among $b_1b_2$, $b_2b_3$, and $b_1b_3$.
  We claim that taking $D' = D$ suffices to complete the proof of the lemma.
  Namely, we prove that $(\torso_G(D),S) \in \ObsFour$.

  \begin{claim}\label{clm:cut-noK4}
    $A_K$ is not a minor of $(\torso_G(D),S)$.
  \end{claim}
  \begin{proofclaim}
    Assume, for the sake of contradiction, that there is a model ${\calN = (B_1,B_2,B_3,B_4)}$ of $A_K$ in $(\torso_G(D),S)$.
    By \cref{obs:no-triangle-minor-one}, each of $b_1$, $b_2$, and $b_3$ lies in a different branch set of $\calN$.
    Without loss of generality, assume that $b_i \in B_i$ for each $i \in [3]$.
    Assume further that $\calN$ is a model as described above with $|B_4|$ minimal and, under this condition, with $|B_1 \cup B_2 \cup B_3|$ maximal.
     Such a choice implies that the vertices of $B_1 \cup B_2 \cup B_3$ have no neighbours outside $B_1 \cup B_2 \cup B_3 \cup B_4$ in $\torso_G(D)$.


    For all distinct $i,j \in [3]$, the only edge between the vertices of $B_i$ and $B_j$ in $\torso_G(D)$ is $b_ib_j$ as otherwise, $A_K$ is a minor of $(\torso_G(D) - b_ib_j,S)$ and it follows from \cref{obs:edges-must-be-used} that $A_K$ is a minor of $(G,S)$, which contradicts the assumption that $(G,S) \in \ObsFour$.
    Recall that $G[C]$ is a forest, so $b_ib_j$ is not an edge of $G$.
    Consequently, there is no $B_i$--$B_j$ edge in $G$.
    Recall that for each distinct $i,j \in [3]$, $P_{ij}$ is a \stpath{b_i}{b_j} in $G$ given by the subdivision $\calM$.
    For an ordered pair $(i,j)$ with distinct $i,j \in [3]$, we call $w_{i,j}$ the first vertex of $P_{ij}$ not in $B_i$ starting from $b_{i}$.
    Note that $w_{i, j} \in B_4$.
    See \cref{fig:cut-noK4}.

    For each $i \in [3]$, let $W_i = \{w_{i,j} : j \in [3] \setminus \{i\}\}$.
    Having $\{i,j_1,j_2\} = [3]$, the paths $P_{i,j_1}$ and $P_{i,j_2}$ meet only in $b_i$; hence, $w_{i,j_1} \neq w_{i,j_2}$; and so, $|W_i| = 2$.
    Recall that each of the branch sets of $\calN$ intersects $S$ by the definition of $A_K$.
    Fix $s \in S \cap B_4$.
    Consider a minimal connected subgraph $R$ of $\torso_G(D)[B_4]$ that contains vertices in each of the sets: $\{s\}$, $W_1$, $W_2$, and $W_3$.
    Clearly, $R$ is a tree with leaves in the set $\{s\} \cup W_1 \cup W_2 \cup W_3$.
    We claim that $W_1 \cup W_2 \cup W_3 \nsubseteq V(R)$.
    Suppose otherwise.
    Consider a leaf $\ell$ distinct from $s$.
    We assumed that for every $i \in [3]$, $W_i \subset V(R)$ and we also know that $|W_i| = 2$.
    It follows that $R - \ell$ is also a connected subgraph of $\torso_G(D)[B_4]$ intersecting each of the sets: $\{s\}$, $W_1$, $W_2$, and $W_3$, which contradicts the minimality of $R$.
    We conclude that $V(R) \subsetneq B_4$.
    Hence $(B_1,B_2,B_3,V(R))$ is a model of $A_K$ in $(\torso_G(D),S)$ that has the fourth branch set smaller than $B_4$.
    This contradicts the choice of $\calN$ and completes the proof of the claim. 
  \end{proofclaim}

        \begin{figure}[tp]
      \centering
        \includegraphics{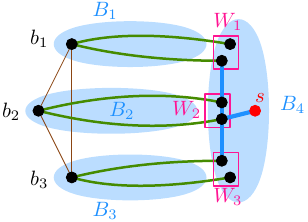}
      \caption{An illustration of the  proof of \cref{clm:cut-noK4} in \cref{lem:cut}.
      The subgraph shown in bold blue is a proper subgraph of $B_4$ which, together with $B_1$, $B_2$, and $B_3$, forms a model of $A_K$.
      }
      \label{fig:cut-noK4}
    \end{figure}

  \begin{claim}\label{clm:cut-noW4}
    $A_W$ is not a minor of $(\torso_G(D),S)$.
  \end{claim}
  \begin{proofclaim}
    Assume, for the sake of contradiction, that there is a model $\mathcal{N}$ of $A_W$ in $(\torso_G(D), S)$.
    We name the vertices of the graph of $A_W$ as follows: the universal vertex is named $c$ and the cycle vertices are named with $1,2,3,4$ in this cyclic order.
    Then, let ${\calN = (B_1,B_2,B_3,B_4,B_c)}$.
    By \Cref{obs:no-triangle-minor-one} each of $b_1$, $b_2$, and $b_3$ lies in a different branch set of $\calN$ and these branch sets correspond to a triangle in $A_W$.
    Thus, without loss of generality, we may assume that $b_1 \in B_1$, $b_2 \in B_2$, and $b_3 \in B_c$.
    Among all such models, we choose one with $B_1 \cup B_2 \cup B_3 \cup B_4 \cup B_c = D$ minimizing $|B_4|$.
    This is possible since $G$, and hence $\torso_G(D)$, is connected.

    By \cref{clm:cut-noK4}, $A_K$ is not a minor of $(\torso_G(D),S)$.
    This implies that neither $B_1$ and $B_3$ nor $B_2$ and $B_4$ are adjacent in $\torso_G(D)$, as otherwise it is easy to find a model of $A_K$ in $(\torso_G(D),S)$.
    This and \cref{obs:edges-must-be-used} (applied similarly as in the proof of \cref{clm:cut-noK4}) imply that all the edges of $P_{12}$ and $P_{13}$ with exactly one endpoint in $B_1$ have the other endpoint in $B_4$.
    For each $i \in \{2,3\}$, fix a subpath $R_i$ of $P_{1i}$ such that $V(R_i) \subset B_4$, and $R_i$ is adjacent to $B_1$ and $B_3 \cup B_c$ in $\torso_G(D)$.
    Since $P_{12}$ and $P_{13}$ are internally disjoint, $R_2$ and $R_3$ are disjoint.
    Let $s \in S \cap B_4$ and let $Q$ be a shortest \stpath{s}{V(R_2) \cup V(R_3)} in $\torso_G(D)[B_4]$.
    Let $R \in \{R_2,R_3\}$ be the path that contains an endpoint of $Q$ and let $R'$ be the other one.
    Let $\{Y,Z\} = \{B_3,B_c\}$ such that $R$ is adjacent to $Y$ in $\torso_G(D)$.
    Finally, fix a vertex $u \in B_4$ such that $u$ is adjacent to $Z$ in $\torso_G(D)$.
    We split the reasoning into two cases depending if it holds that $u \in L$ where $L = V(Q) \cup V(R)$.
    See \cref{fig:cut-noW4-K4}.

    First, assume that $u \in L$.
    Let $C$ be the component of $\torso_G(D)[B_4] - L$ containing $R'$.
    Let $\calN' = (B_1',B_2',B_3',B_4',B_c')$ be obtained from $\calN$ by setting $B_1' = B_1 \cup V(C)$ and $B_4' = B_4 \setminus V(C)$ 
    and leaving the other branch sets unchanged.
    Since $R'$ is adjacent to $B_1$ in $\torso_G(D)$, the graph $\torso_G(D)[B_1 ']$ is connected.
    Also, since $L$ induces a connected subgraph and all the components of $\torso_G(D)[B_4]-L$ have a neighbour in $L$, the graph $\torso_G(D)[B_4']$ is connected.
    Since $L \subset B_4'$, $u \in L$, and $V(R) \subset L$, the set $B_4'$ is adjacent to all $B_1'$, $B_3'$, and $B_c'$ in $\torso_G(D)$.
    Also, recall that $s \in L \subset B_4'$.    
    All this implies that $\calN'$ is a model of $A_W$ in $(\torso_G(D),S)$.
    However, $|B_4'| = |B_4 \setminus V(C)| < |B_4|$, which contradicts the minimality of $\calN$.

    Second, assume that $u \notin L$.
    Let $C$ be the component of $\torso_G(D)[B_4] - u$ containing $L$.
    Let $\calN' = (B_1',B_2',B_3',B_4',B_c')$ be obtained from $\calN$ by setting $B_4' = V(C)$ and replacing $Z$ with $Z' = Z \cup (B_4 \setminus V(C))$, 
    and leaving the other branch sets unchanged.
    Since $\torso_G(D)[B_4]$ is connected, every component of $\torso_G(D)[B_4]-u$ is adjacent to $u$.
    Hence, $B_4\setminus V(C)$ induces a connected subgraph and, because $u$ is adjacent to $Z$, so does $Z'$.
    Since $L \subset V(C)$ and $V(R) \subset L$, the set $B_4'$ is adjacent to $B_1$ and $Y$ in $\torso_G(D)$.
    Also, $u \in Z'$, hence, $B_4'$ is adjacent to $Z'$ in $\torso_G(D)$. 
    Also, recall that $s \in L \subset B_4'$.
    All this implies that $\calN'$ is a model of $A_W$ in $(\torso_G(D),S)$.
    However, $|B_4'| = |V(C)| < |B_4|$, which contradicts the minimality of $\calN$.
    A contradiction in both cases completes the proof of the claim.
\end{proofclaim}

    \begin{figure}[tp]
      \centering
      \includegraphics{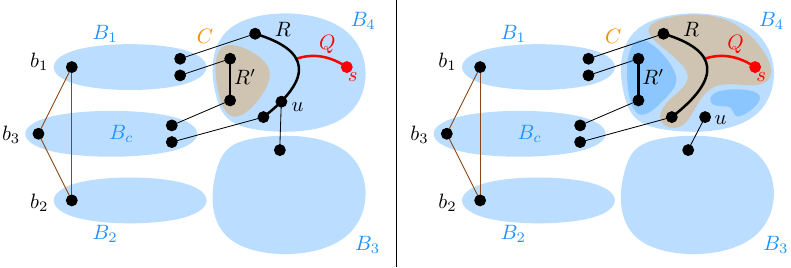}
      \caption{
      An illustration of the  proof of \cref{clm:cut-noW4} in \cref{lem:cut}.
      On the left, the case where $u \in L$, and on the right the opposite case.
      }
      \label{fig:cut-noW4-K4}
    \end{figure}

  By \cref{clm:cut-noK4,clm:cut-noW4}, $(\torso_G(D),S) \in \ObsFour$.
  Therefore, $D' = D$ witnesses the lemma and the proof is completed.
\end{proof}


\begin{lemma}\label{lem:certify}
    For every annotated graph $(G,S)$, if $(G,S) \in \Forb(K_4)^{\torsobullet}$, then $G$ has no $S$-linked subdivision of $K_4$.
\end{lemma}

\begin{proof}
    Recall that $(G,S) \in \Forb(K_4)^{\torsobullet}$ if and only if there exists a set $S'$ with ${S \subset S' \subset V(G)}$ such that the graph $\torso_G(S')$ does not contain $K_4$ as a minor.
    Assume, for the sake of contradiction, that there is an annotated graph $(G,S)$ with $(G,S) \in \Forb(K_4)^\torsobullet$ containing an $S$-linked subdivision of $K_4$.
    Fix such $(G,S)$ with $|V(G)|$ minimal.
    Let ${\mathcal M = ((b_1, b_2, b_3, b_4), (P_{ij} : i, j \in [4], i \neq j))}$ be an $S$-linked subdivision of $K_4$ in $G$.
    Since $(G,S) \in \Forb(K_4)^\torsobullet$, there exists a set $S'$ with $S \subset S' \subset V(G)$ such that $K_4$ is not a minor of $\torso_G(S')$.
    Note that $S' \neq V(G)$ as otherwise $\calM$ gives a model of $K_4$ in $\torso_G(S')$.
    Also, every component of $G - S'$ has at most three neighbours in $S'$ since the neighbourhood of such a component is a clique in $\torso_G(S')$.

    Let $C$ be a component of $G - S'$ and let $D = V(G) \setminus V(C)$.
    We claim that $(\torso_G(D),S)$ contains an $S$-linked subdivision of $K_4$.
    Since by \cref{lem:compose}, $\torso_G(S') = \torso_{\torso_{G}(D)}(S')$, the claim provides an annotated graph that is a counterexample to the statement of the lemma with fewer vertices than $(G,S)$, which will be a contradiction.
    Let $\calL = (L_1, L_2, L_3, L_4)$ be a \stlinkage{B(\calM)}{S} such that $L_i$ has endpoint $b_i$ for every $i \in [4]$.
    Let $X$ be the set of neighbours of $V(C)$ in $G$.
    Recall that $|X| \leq 3$ and that $X$ induces a clique in $\torso_G(D)$.
    For a path $P$ in $G$ with both endpoints in $D$, let $\pi(P)$ be the path in $\torso_G(D)$ obtained from $P$ by replacing each segment of $P$ outside $D$ with the edge of $\torso_G(D)$ witnessed by the segment. 
    Note that $V(\pi(P)) \subseteq V(P)$.

    Suppose that $|B(\calM) \cap D| = 4$.
    In this case, $B(\calM) \subset D$.
    Then, $((b_1, b_2, b_3, b_4), (\pi(P_{ij}) : i, j \in [4], i \neq j))$ is a subdivision of $K_4$ in $\torso_G(D)$, which is $S$-linked, as witnessed by the \stlinkage{B(\calM)}{S} $(\pi(L_1), \pi(L_2), \pi(L_3), \pi(L_4))$ in $\torso_G(D)$.

    We may now assume that $B(\calM)\cap V(C)\neq\emptyset$.
    Since $|\calL|=4$ and $|X|\leq 3$, one path of $\calL$ avoids $X$, so its endpoint in $B(\calM)$ lies in $D\setminus X$.
    We cannot have both $|B(\calM) \cap V(C)| = 2$ and $|B(\calM) \cap (D \setminus X)| = 2$, since the four subdivision paths joining these two pairs of branch vertices would meet $X$ in four distinct vertices.
    Therefore, either $|B(\calM) \cap V(C)|  = 1$ or $|B(\calM) \cap (D \setminus X)|  = 1$.

    \begin{figure}[tp]
      \centering
      \includegraphics{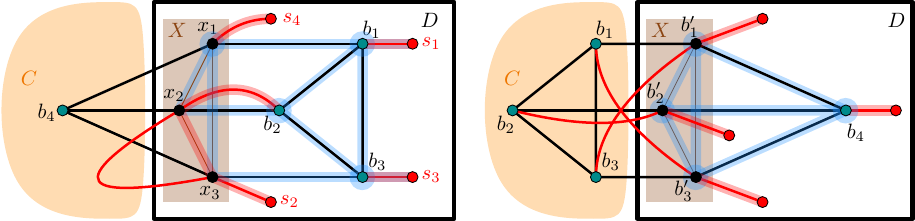}
      \caption{
      An illustration of the proof of \cref{lem:certify}.
      On the left, the case where $|B(\calM) \cap V(C)| = 1$ and on the right, the case where $|B(\calM) \cap (D \setminus X)| = 1$.
      In the left drawing, note that $x_1 = b_4'$.
      }
      \label{fig:smaller-S-linked}
    \end{figure}

    First, assume that $|B(\calM) \cap V(C)| = 1$ and, without loss of generality, assume that $b_4 \in V(C)$.
    See the left side of \cref{fig:smaller-S-linked}.
    Let $b_4'$ be the last vertex of $X$ on $L_4$ when traversing it from $b_4$ towards $S$.
    The three paths $P_{i4}$ for $i \in [3]$ meet $X$ in distinct vertices, so each meets $X$ exactly once.
    For every $i \in [3]$, let $x_i$ be the vertex in $X$ of $P_{i4}$, and let $P_{i4}'$ be the subpath of $P_{i4}$ between $x_i$ and $b_i$, with the edge $x_ib_4'$ added if $x_i \neq b_4'$.
    Let $b_i' = b_i$ for every $i \in [3]$ and $P_{ij}' =\pi(P_{ij})$ for all distinct $i,j \in [3]$. 
    Also, let $L_i' = \pi(L_i)$ for every $i \in [3]$ and let $L_4'$ be the subpath of $L_4$ between $b_4'$ and $S$.
    Then, $((b_1', b_2', b_3', b_4'), (P_{ij}' : i, j \in [4], i \neq j))$ is a subdivision of $K_4$ in $\torso_G(D)$, which is $S$-linked, as witnessed by the \stlinkage{\{b_1',b_2',b_3',b_4'\}}{S} $(L_1', L_2', L_3', L_4')$ in $\torso_G(D)$.

    Second, assume that $|B(\calM) \cap (D \setminus X)| = 1$ and, without loss of generality, assume that $b_4 \in D \setminus X$.
    See the right side of \cref{fig:smaller-S-linked}.
    For every $i \in [3]$, let $b_i'$ be the vertex in $X$ of $P_{i4}$, and let $P_{i4}'$ be the subpath of $P_{i4}$ between $b_i'$ and $b_4$.
    Let $b_4' = b_4$ and let $P_{ij}' = b_i'b_j'$ for all distinct $i,j \in [3]$.
    Since $b_1,b_2,b_3 \in V(C) \cup X$ and $S \subset D$, each of the paths $L_1$, $L_2$, and $L_3$ intersects $X$ in a distinct vertex.
    Consider the \stsubpaths{X}{S} of these paths and call them $L_1'$, $L_2'$, and $L_3'$ so that $b_i'$ is an endpoint of $L_i'$ for every $i \in [3]$.
    Also, let $L_4' = L_4$.
    Then, $((b_1', b_2', b_3', b_4'), (P_{ij}' : i, j \in [4], i \neq j))$ is a subdivision of $K_4$ in $\torso_G(D)$, which is $S$-linked, as witnessed by the \stlinkage{\{b_1',b_2',b_3',b_4'\}}{S} $(L_1', L_2', L_3', L_4')$ in $\torso_G(D)$.

    This completes the proof of the claim that $(\torso_G(D),S)$ contains an $S$-linked subdivision of $K_4$.
    As discussed, this contradicts the minimality of our counterexample $(G,S)$ and concludes the proof of the lemma.
\end{proof}

We now combine \cref{lem:cut,lem:certify} to prove \cref{thm:main}.

\begin{proof}[Proof of \cref{thm:main}]
    It is easy to check that $A_K,A_W \notin \Forb(K_4)^\torsobullet$.
    Therefore, $\Forb(K_4)^\torsobullet \subset \ObsFour$.
    It suffices to prove the other inclusion, i.e.\ $\ObsFour \subset \Forb(K_4)^\torsobullet$.
    Suppose to the contrary that there exists $(G,S) \in \ObsFour \setminus \Forb(K_4)^\torsobullet$.
    We fix such an annotated graph $(G,S)$ with $(|V(G)| , |E(G)| + |S|)$ lexicographically minimal.
    Since $(G,S) \notin \Forb(K_4)^\torsobullet$, for every set $S'$ with $S \subset S' \subset V(G)$, $\torso_G(S')$ contains a model of $K_4$.
    In particular, $G$ contains a model of $K_4$.
    Since the maximum degree of $K_4$ is equal to $3$, $G$ contains a subdivision of $K_4$.

    If $G$ contains a subdivision of $K_4$ that is not $S$-linked, then by \cref{lem:cut}, there exists a set $D'$ with
  $S \subseteq D' \subsetneq V(G)$ and $(\torso_G(D'), S) \in \ObsFour$.
  As $|D'| < |V(G)|$, the minimality of $(G,S)$ gives $(\torso_G(D'), S) \in
  \Forb(K_4)^\torsobullet$, witnessed by some set $S''$ with
  $S \subseteq S'' \subseteq D'$.
  By \cref{lem:compose},
  $\torso_G(S'') = \torso_{\torso_G(D')}(S'')$ has no $K_4$ minor, so
  $(G,S) \in \Forb(K_4)^\torsobullet$, which is a contradiction.

  It follows that every subdivision of $K_4$ in $G$ is $S$-linked.
  Let $\calM = ((b_1, b_2, b_3, b_4),(P_{ij} : i,j \in [4], i \neq j))$ be a subdivision of $K_4$ in $G$ with $|V(\calM)|$ minimal.
  Also, let \(\calL=(L_1,L_2,L_3,L_4)\) be a \stlinkage{B(\calM)}{S} in \(G\), indexed so that $b_i$ is an endpoint of \(L_i\) for every $i \in [4]$; let \(s_i\in S\) be the other endpoint of $L_i$; thus, \(L_i\) is a \stpath{b_i}{s_i}.
  The minimality of $(G,S)$ implies the following statements. 

  \begin{claim} \ \ \label{claim:minimality}
      The annotated graph $(G, S)$ satisfies the following properties:
      \begin{enumerate}
          \item $S = \{s_1, s_2, s_3, s_4\}$. \label{item-S}
          \item $V(G) = V(\calM) = V(\calL)$. \label{item-V}
          \item $E(G) = E(\calM) \sqcup E(\calL)$. \label{item-E} 
      \end{enumerate}
  \end{claim}
  \begin{proofclaim}
      Note that the minimality of $(G,S)$ implies that if an annotated graph $(H,T)$ is a minor of $(G,S)$ and these two annotated graphs are not isomorphic, then $(H,T) \in \Forb(K_4)^\torsobullet$.
      In this case, \cref{lem:certify} implies that no subdivision of $K_4$ in $(H,T)$ is $T$-linked.

    If any of \ref{item-S}, \ref{item-V}, and \ref{item-E} fails, we construct a minor $(H,T)$ of $(G,S)$, where these two annotated graphs are not isomorphic such that $(H,T)$ contains a $T$-linked subdivision of $K_4$.

    If \ref{item-S} fails, then we set $H= G$ and $T= \{s_1, s_2, s_3, s_4\}$.
    We may therefore assume that \ref{item-S} holds.
    If \ref{item-V} fails, then there exists $u \in V(G) \setminus (V(\calM) \cap V(\calL))$.
    In this case, we obtain $(H,T)$ from $(G,S)$ by contracting an edge of $E(\calM)\cup E(\calL)$ incident with $u$ if one exists, and deleting $u$ otherwise.
    If \ref{item-E} fails, then there exists either $e \in E(G) \setminus (E(\calM) \cup E(\calL))$ or $e \in E(\calM) \cap E(\calL)$.
    We obtain $(H,T)$ from $(G,S)$ by deleting $e$ in the former case, and by contracting $e$ in the latter case.

    In all the cases, it is easy to check that $(H,T)$ contains a $T$-linked subdivision of $K_4$, which is a contradiction.
%
%
%
  \end{proofclaim}

      \begin{figure}[tp]
      \centering
      \includegraphics{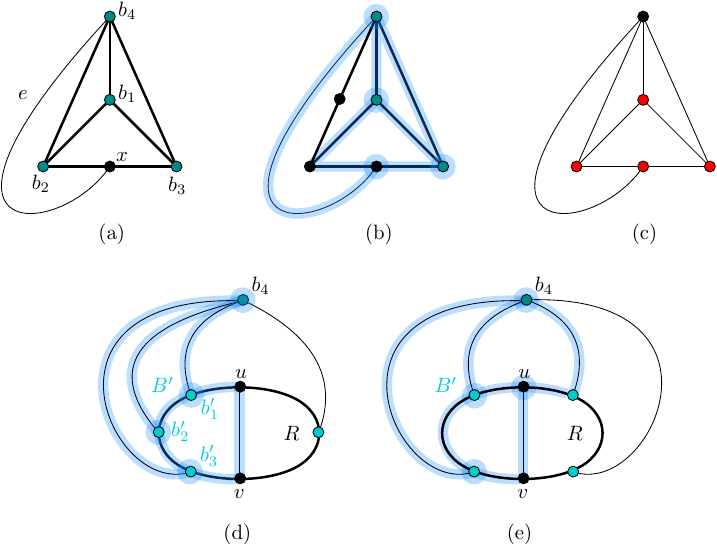}
      \caption{
      An illustration of the proof of \cref{thm:main}.
      The bold lines denote paths and the thin lines denote edges.
      Part (a) shows the subdivision $\calM$ and an edge $e$ of $\calL$ in the case where $E(\calL) \neq \emptyset$.
      Part (b) illustrates the case where $|E(P_{24})| > 1$ and shows how to build a subdivision of $K_4$ with fewer vertices than $\calM$ in this case.
      Part (c) shows the case where $|E(P_{i4})| = 1$ for every $i \in [3]$ and $E(\calL) = \{e\}$.
      In this case, the shown annotated graph is isomorphic to $A_W$.
      Parts (d) and (e) depict the case where $\calL$ has more edges than just $e$.
      In (d), there are three vertices of $B'$ on one \q{side} of $uv$ and in (e), there are two such vertices.
      In both cases, we show a subdivision of $K_4$ with fewer vertices than $\calM$.
      }
      \label{fig:S-linked}
    \end{figure}

    Recall that $(G,S) \in\ObsFour$ by the very first assumption.
    If $E(\calL) = \emptyset$, then by \cref{claim:minimality}.\ref{item-V}, $(G,S)$ is isomorphic to $A_K$, which is a contradiction.
    Thus, $E(\calL) \neq \emptyset$. Let $e \in E(\calL)$ have an endpoint in $B(\calM)$, without loss of generality, in $b_4$.
    Let $x$ be the other endpoint of $e$.
    If $x \in V(P_{i4})$ for some $i \in [3]$, then by \cref{claim:minimality}.\ref{item-E}, $b_4$ and $x$ are not adjacent in $P_{i4}$ and $e$ can be used as a shortcut in the path $P_{i4}$, giving a subdivision of $K_4$ in $G$ with fewer vertices than $\calM$, which contradicts the minimality of $\calM$.
    Hence, $x \in R$, where $R = P_{12} \cup P_{23} \cup P_{13}$.
    Note that $x \notin \{b_1, b_2, b_3\}$ by the definition of $\calL$.
    See part (a) of \cref{fig:S-linked}.

    We claim that $|E(P_{i4})| = 1$ for every $i \in [3]$.
    Suppose to the contrary that $|E(P_{i4})| > 1$ for some $i \in [3]$.
    Then, $R \cup b_4x \cup \bigcup_{j \in [3] \setminus\{i\}} P_{j4}$ contains a subdivision of $K_4$ and this subdivision has fewer vertices than $\calM$, which is a contradiction with the minimality of $\calM$.
    See part (b) of \cref{fig:S-linked}.
    This yields the claim.

    If $E(\calL) = \{e\}$, then $|V(\calL)| = 5$ and by \cref{claim:minimality}, $(G,S)$ is isomorphic to $A_W$, which contradicts $(G,S) \in \ObsFour$.
    See part (c) of \cref{fig:S-linked}.
    Therefore, $e$ is not the only edge of $\calL$.
    Let $e' = uv$ be an edge of $E(\calL) \setminus \{e\}$.
    Since each $P_{i4}$ for $i\in[3]$ consists of a single edge, $V(R)=V(\calM)\setminus\{b_4\}=V(\calL)\setminus\{b_4\}$ by \cref{claim:minimality}.\ref{item-V}.
    The only edge of $E(\calL)$ incident with $b_4$ is $e$, so $u,v \in V(R)$.
    By \cref{claim:minimality}.\ref{item-E}, $uv \notin E(R)$.
    Let $Q_1$ and $Q_2$ be the two distinct \stpaths{u}{v} in $R$.
    Note that both of these paths contain internal vertices.
    Let $B' = \{b_1, b_2, b_3\} \cup \{x\}$.
    If for some $i \in [2]$, the set $V(Q_i)$ contains three vertices $b_1'$, $b_2'$, and $b_3'$ of $B'$, then $Q_i \cup uv \cup \bigcup_{j \in [3]} b_j'b_4$ contains a subdivision of $K_4$ and this subdivision has fewer vertices than $\calM$, which is a contradiction.
    See part (d) of \cref{fig:S-linked}.
    Thus, for every $i \in [2]$, the set $V(Q_i) \setminus \{u,v\}$ contains exactly two vertices of $B'$.
    Let $\{b_1',b_2'\} = B' \cap V(Q_1)$ and $\{b_3',b_4'\} = B' \cap V(Q_2)$.
    Let $Q$ be the \stsubpath{\{u,v\}}{b_3'} of $Q_2$ avoiding $b_4'$.
    Then, $Q_1 \cup uv \cup Q \cup \bigcup_{j \in [3]} b_j'b_4$ contains a subdivision of $K_4$ and this subdivision has fewer vertices than $\calM$, which is a contradiction.
    See part (e) of \cref{fig:S-linked}.
    This completes the proof of the theorem.
\end{proof}

\section{Proof of Theorem \ref{thm:outerplanar}}\label{sec:outerplanar}

\begin{figure}[tp]
      \centering
      \includegraphics{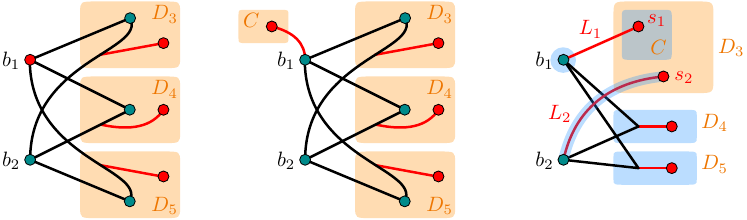}
      \caption{
      An illustration of the final argument in the proof of \cref{thm:outerplanar}.
    From left to right, the drawings depict the cases:
    $\{b_1, b_2\}\cap S \neq \emptyset$; there exists a component $C$ of $G - \{b_1,b_2\}$ containing a vertex in $S$ with $C \notin \{D_3,D_4,D_5\}$; $|V(D_i) \cap S| \geq 2$ for some $i \in \{3,4,5\}$.
    In the first case, $b_1 \in S$ and in the last case $i = 3$.
    In each case, we find a model of $A_B$.
    These models are clear in the first two cases. In the last one, we use blue to denote the branch sets.
      }
      \label{fig:outerplanar-cases}
    \end{figure}

We first give an overview of the proof of \cref{thm:outerplanar}.
The more difficult inclusion is $\Forb(A_K, A_W, A_B) \subseteq \Outer^\torsobullet$.
In the first step, we show that it suffices to prove this inclusion for annotated graphs $(G,S)$ where $G$ is $K_4$-minor-free. 
To this end, we apply \cref{thm:main}, which implies that any annotated graph $(G,S)$ excluding $A_K$ and $A_W$ as a minor admits a set $S'\supseteq S$ of vertices such that $G'=\torso_G(S')$ is $K_4$-minor-free. 
We show that if $(G,S)$ is also $A_B$-minor-free, then $(G',S)$ is.
Finally, if $G'$ has an outerplanar torso on a superset of $S$, then so does $G$. 
For the second step, we consider a hypothetical minimal counterexample $(G, S) \in \Forb(A_K, A_W, A_B) \setminus \Outer^\torsobullet$ with $G$ being $K_4$-minor-free.
In particular, $G$ is not outerplanar, so it contains a $K_{2,3}$-subdivision.
Such a subdivision can be seen as two degree-three vertices connected by three pairwise internally disjoint paths.
Deleting the two degree-three vertices leaves the interiors of the paths in distinct components; otherwise $G$ contains a $K_4$-minor. 
Minimality forces each of these three components to meet $S$, and a fourth vertex of $S$ yields an $A_B$-model in $(G,S)$, which is a contradiction; see \cref{fig:outerplanar-cases}.

\begin{proof}[Proof of \cref{thm:outerplanar}]
    Recall that $\Outer = \Forb(K_4,K_{2,3})$.
    It is easy to check that ${A_K, A_W, A_B\not\in \Outer^\torsobullet}$. 
    Therefore $\Outer^\torsobullet\subseteq \Forb(A_K, A_W, A_B)$. It suffices to prove the other inclusion, i.e., $\Forb(A_K, A_W, A_B) \subseteq \Outer^\torsobullet$.
    Let $\calC$ be the class of all annotated graphs $(G, S)$ such that $K_4$ is not a minor of $G$.
    We first prove that it suffices to show $\Forb(A_K, A_W, A_B) \cap \calC \subseteq \Outer^\torsobullet$.

    \begin{claim}\label{claim:inclusion-with-C}
    If $\Forb(A_K, A_W, A_B) \cap \mathcal C\subseteq \Outer^\torsobullet$,
    then
    $\Forb(A_K, A_W, A_B) \subseteq \Outer^\torsobullet$.
    \end{claim}
    \begin{proofclaim}
        Assume that $\Forb(A_K, A_W, A_B) \cap \mathcal C\subseteq \Outer^\torsobullet$.
    Suppose to the contrary that there exists $(G,S) \in \ObsOuter \setminus \Outer^\torsobullet$.
  By \cref{thm:main}, $\ObsOuter \subseteq \ObsFour = \Forb(K_4)^\torsobullet$, which together with the definition of $\Forb(K_4)^\torsobullet$ implies
  that there exists a set $S'$ with $S \subset S' \subset V(G)$ such that $K_4$ is not a minor of $\torso_G(S')$.
  Since $K_4$ is a minor of the underlying graphs of both $A_K$ and $A_W$, neither $A_K$ nor $A_W$ is a minor of $(\torso_G(S'), S)$.
  Therefore, $(\torso_G(S'), S) \in \Forb(A_K, A_W)$.
  Due to the fact that $K_4$ is not a minor of $\torso_G(S')$, no component of $G-S'$ is adjacent to more than three vertices in $S'$. 
  Note that the underlying graph of $A_B$ is triangle-free.
  Thus, if $A_B$ is a minor of $(\torso_G(S'), S)$, then $A_B$ is a minor of $(G,S)$ by \cref{obs:no-triangle-minor-one-many}. 
  However, $(G,S) \in \ObsOuter$, so $A_B$ is not a minor of $(G,S)$.
  Altogether, this implies $(\torso_G(S'), S)\in\Forb(A_K, A_W, A_B)$.
  
    Recall that $K_4$ is not a minor of $\torso_G(S')$, so $(\torso_G(S'),S) \in \calC$.
    It follows that $(\torso_G(S'), S) \in \Forb(K_4,K_{2,3})^\torsobullet$.
  In particular, there exists a set $S''$ with $S \subset S'' \subset S'$ such that neither $K_4$ nor $K_{2,3}$ is a minor of  $\torso_{\torso_G(S')}(S'')$.
  By \cref{lem:compose}, this implies that neither $K_4$ nor $K_{2,3}$ is a minor of $\torso_G(S'')$.
  However, this implies that $(G,S) \in \Outer^\torsobullet$, which is a contradiction.
    \end{proofclaim}
    
    \cref{claim:inclusion-with-C} implies that it suffices to show 
    $\Forb(A_K, A_W, A_B) \cap \calC \subseteq \Outer^\torsobullet $.
 Suppose to the contrary that the inclusion fails, and fix $(G,S) \in (\Forb(A_K, A_W, A_B) \cap \calC) \setminus  \Outer^\torsobullet$ with $|V(G)|$ minimal.

    We first state and prove a consequence of the minimality of $(G,S)$ and then two simple properties of $(G,S)$.
    
  \begin{claim}\label{clm:minimality}
    There does not exist a set $D$ with $S \subset D \subsetneq V(G)$ such that $(\torso_G(D),S)$ is a minor of $(G,S)$.
  \end{claim}

  \begin{proofclaim}
      Suppose to the contrary that there is such a set $D$.
    It follows that $(\torso_G(D),S)\in \Forb(A_K, A_W, A_B)\cap \calC$.
    Since $D \neq V(G)$, by the minimality of $(G,S)$, we have $(\torso_G(D),S) \in \Outer^\torsobullet$.
    In particular, there exists a set $S'$ with $S \subset S' \subset D \subset V(G)$ such that $\torso_{\torso_G(D)}(S') \in \Outer$.
    By \cref{lem:compose}, this gives $\torso_G(S') \in \Outer$, and therefore, $(G,S) \in \Outer^\torsobullet$, which is a contradiction.
  \end{proofclaim}
    
  \begin{claim}\label{clm:outer-rooted}
    For every $X \subseteq V(G)$ with $|X|\leq 2$, every component
    of $G-X$ contains a vertex in $S$.
  \end{claim}
  \begin{proofclaim}
    Let $X \subset V(G)$ with $|X| \leq 2$ and suppose to the contrary that there is a component $C$ of $G - X$ such that $C$ has no vertices in $S$. 
    By \cref{obs:torso-minor}.\ref{item-2}, $(\torso_G(V(G)\setminus V(C)),S)$ is a minor of $(G,S)$.
    Now, the claim follows from \cref{clm:minimality} applied with $D = V(G) \setminus V(C)$.
  \end{proofclaim}
    
  \begin{claim}\label{clm:outer-2-connect}
    $G$ is $2$-connected.
  \end{claim}
  \begin{proofclaim}
    As $(G, S)$ is minimal, it follows that $G$ is connected.
    Also, $G$ has more than two vertices, since otherwise $G$ itself is outerplanar.
    For the sake of contradiction, assume that $G$ has a cut-vertex.
    In other words, there exists a separation $(C,D)$ of $G$ of order $1$ with both $C \setminus D$ and $D \setminus C$ nonempty.
    Let $C \cap D = \{w\}$.
    \Cref{clm:outer-rooted} implies that both $C \setminus D$ and $D \setminus C$ intersect $S$.
    Put $S_C = (S\cap C)\cup \{w\}$ and $S_D = (S\cap D)\cup \{w\}$.
    By contracting either $G[D]$ or $G[C]$,
    we obtain that $(G[C],S_C)$ and $(G[D],S_D)$ are minors of $(G,S)$.
    In particular, both these annotated graphs are in $\Forb(A_K, A_W, A_B)\cap \calC$.
    By the minimality of $(G,S)$, we also have that $(G[C],S_C)$ and $(G[D],S_D)$ are in $\Outer^\torsobullet$.
    In particular, there exist sets $S_C'$ and $S_D'$ with $S_C\subset S_C' \subset C$ and $S_D\subset S_D' \subset D$ such that $\torso_{G[C]}(S_C')$ and $\torso_{G[D]}(S_D')$ are outerplanar.
    Since $w \in S_C \cap S_D$, we have $\torso_G(S_C'\cup S_D')=\torso_{G[C]}(S_C')\cup \torso_{G[D]}(S_D')$.
    It follows that $\torso_G(S_C'\cup S_D')$ is also outerplanar.
    However, $S_C' \cup S_D'$ then witnesses that $(G,S) \in \Outer^\torsobullet$, which is a contradiction.
  \end{proofclaim}

    Since $(G,S) \notin \Outer^\torsobullet = \Forb(K_4,K_{2,3})^\torsobullet$, either $K_4$ or $K_{2,3}$ is a minor of $G$.
    Since $(G,S) \in \calC$, $K_{2,3}$ must be a minor of $G$.
    Furthermore, since the maximum degree of $K_{2,3}$ is equal to $3$, $G$ contains a subdivision $\mathcal M=((b_1, b_2, b_3, b_4, b_5), (P_{i j} : (i, j)\in \{1,2\}\times \{3, 4, 5\}))$ of $K_{2,3}$.
  For each $i\in \{3, 4, 5\}$, let $Q_i = P_{1i}\cup P_{2i}$ and $Q_i' = Q_i - \{b_1,b_2\}$. 
  Note that $Q_i'$ and $Q_j'$ are disjoint for distinct $i,j \in \{3,4,5\}$.

  \begin{figure}[tp]
      \centering
      \includegraphics{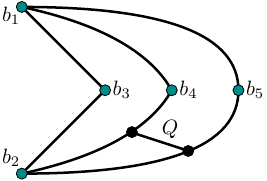}
      \caption{
      An illustration of a step in the proof of \cref{thm:outerplanar}.
      The depicted graph is a subdivision of $K_4$.
      }
      \label{fig:outerplanar}
    \end{figure}

  We claim that for distinct $i,j \in \{3,4,5\}$, $Q_i'$ and $Q_j'$ lie in different components of $G - \{b_1,b_2\}$.
  Otherwise, there are distinct $i,j \in \{3,4,5\}$  and a \stpath{V(Q_i')}{V(Q_j')} $Q$ avoiding $Q_k$ where $\{i,j,k\} = \{3,4,5\}$.
  Then $Q_i \cup Q_j \cup Q_k \cup Q$ contains a minor of $K_4$, which is a contradiction; see \cref{fig:outerplanar}. 
  Thus, the claim follows.
    For each $i\in \{3, 4, 5\}$, let $D_i$ be the component of $G-\{b_1, b_2\}$ containing $Q_i'$;
    by \cref{clm:outer-rooted} it follows that $V(D_i)\cap S\neq \emptyset$.

    Since $(G, S)\not\in \Outer^\torsobullet = \Forb(K_4, K_{2, 3})^\torsobullet$, we have $|S|\geq 4$.
    As discussed, for every $i \in \{3,4,5\}$, $|V(D_i) \cap S| \geq 1$.
    We consider the fourth vertex of $S$.
    One of the following holds:
    $\{b_1, b_2\}\cap S \neq \emptyset$, 
    or there exists a component $C$ of $G - \{b_1,b_2\}$ containing a vertex in $S$ with $C \notin \{D_3,D_4,D_5\}$, 
    or $|V(D_i) \cap S| \geq 2$ for some $i \in \{3,4,5\}$.
    We discuss the cases one by one.
    See \cref{fig:outerplanar-cases}.

    If $\{b_1, b_2\}\cap S \neq \emptyset$, 
    then 
    $(\{b_1\}, \{b_2\}, V(D_3), V(D_4), V(D_5))$ is a model of $A_B$ in $(G,S)$, a contradiction.
    
    If there exists a component $C$ of $G - \{b_1,b_2\}$ containing a vertex in $S$ with $C \notin \{D_3,D_4,D_5\}$, 
        then $b_1$ or $b_2$, say $b_1$, has a neighbour in $V(C)$,
    and so $(\{b_1\} \cup V(C), \{b_2\}, V(D_3), V(D_4), V(D_5))$
    is a model of $A_B$ in $(G,S)$, a contradiction.
    
    Finally, suppose that there exists $i\in \{3, 4, 5\}$ with $|V(D_i)\cap S|\geq 2$; without loss of generality, assume that $i =3$.
    Let $s_1, s_2\in V(D_3) \cap S$ be distinct.
    By \cref{clm:outer-2-connect}, $G$ is $2$-connected.
    Therefore, by Menger's theorem, there exists a \stlinkage{\{b_1,b_2\}}{\{s_1,s_2\}} $\calL=(L_1,L_2)$ of size $2$ in $G$.
    Since the neighbourhood of $V(D_3)$ is $\{b_1,b_2\}$,
    we have $V(\calL)\subseteq V(D_3)\cup\{b_1,b_2\}$.
    We may assume that $L_i$ is \stpath{b_i}{s_i} for every $i \in [2]$.
    Let $C$ be the component of $D_3 - V(L_2)$ containing $s_1$.
    Then, $(\{b_1\}, V(L_{2}), V(C), V(D_4), V(D_5))$ is a model of $A_B$ in $(G,S)$, which is a contradiction.
    This completes the proof.
\end{proof}

\section{Open problems}\label{sec:open}

The most interesting next challenge is finding the minimal set of forbidden minors for the class $\calP^\torsobullet$ where \defin{$\calP$} is the class of all planar graphs.

\begin{problem}
    Determine the minor-minimal annotated graphs outside $\calP^\torsobullet$.
\end{problem}

Note that not all classes of annotated graphs closed under taking minors can be expressed as $\calC^\torsobullet$ for some class of graphs $\calC$ closed under taking minors.
Indeed, consider for example the class of all annotated graphs $(G,S)$ such that $G$ admits a planar embedding with $S$ in the outer face.

\begin{problem}
    Characterize all annotated graphs $A$ for which there exists a class of graphs $\calC$ closed under taking minors with $\Forb(A) = \calC^\torsobullet$.
\end{problem}

\section*{AI Statement}
The authors found a proof of \cref{thm:main} with no AI assistance.
Later, interactions with ChatGPT-6 Astra and Claude Opus 5.5 led to substantial simplifications of the proof.
The proof for the outerplanar case (\cref{thm:outerplanar}) was obtained as a combination of the ideas of human authors and AI input.
AI was also used for proofreading the manuscript before submission.
The authors take responsibility for the mathematical correctness of the presented arguments.

\bibliographystyle{plain}
\bibliography{bibliography}
\end{document}